\documentclass[11pt,twoside]{article}
\def\instrdate{}

\title{Quantitative Positivity of the Fourth Order \(Q\)-Curvature and Applications to Higher Order Elliptic Equations}
\author{Jianlun Liu$^{1}$, Hang Lyu$^{1}$, Hong-Rui Sun$^{1}$ and Ziheng Zhang$^{2}$ \instrdate\\[.5ex]
 $^{1}$School of Mathematics and Statistics, Lanzhou University,\\Lanzhou 730000, People's Republic of China\\$^{2}$School of Mathematical Sciences, Tiangong University,\\Tianjin 300387, People's Republic of China}
\date{}

\usepackage{amssymb}
\usepackage{amsmath}
\chardef\bslchar=`\\ 

\providecommand{\qedsymbol}{\leavevmode
  \hbox to.77778em{%
  \hfil\vrule
  \vbox to.675em{\hrule width.6em\vfil\hrule}%
  \vrule\hfil}}

\begingroup \catcode`\>=13 
\gdef\?#1>{{\normalfont$\langle$\textit{#1}$\rangle$}}
\gdef\0{\relax}
\endgroup
\def\<#1>{{\normalfont$\langle$\textit{#1}$\rangle$}}

\def\latex/{{\protect\LaTeX}}

\usepackage{url}
\usepackage[breaklinks]{hyperref}
\newtheorem{theorem}{Theorem}[section]

\newtheorem{remark}[theorem]{Remark}

\begin{document}
\maketitle
\begingroup
\renewcommand{\thefootnote}{\fnsymbol{footnote}}
\endgroup
\markboth{J. Liu, H. Lyu, H.R. Sun and Z. Zhang}{Quantitative Positivity of the Fourth Order \(Q\)-Curvature}


\begin{abstract}{\tiny }
	This paper establishes a new quantitative relationship between the fourth order and second order \(Q\)-curvatures of conformally Euclidean metrics on \(\mathbb{R}^n\), where \(n\geq 2m\geq 6\) are integers. Under suitable assumptions, we derive an explicit pointwise lower bound for \(Q_g^{(4)}\) in terms of the square of \(Q_g^{(2)}\), which in particular yields its strict positivity in both critical and non-critical dimensions. We further apply this quantitative relationship to higher order elliptic equations and derive explicit lower bounds for Laplacian expressions involving powers or exponentials of the solutions. Our results extend and strengthen the positivity results obtained by Li and Xu (J. Funct. Anal. 289 (2025), 111011) and Li, Wei and Xu (arXiv:2506.20165, 2025). To the best of our knowledge, this is the first work to establish an explicit quantitative lower bound relating higher order and lower order \(Q\)-curvatures. 

\end{abstract}

\vspace{1ex}
{\footnotesize
	\par
	\vspace{0.5ex}
	 \par
	Higher order elliptic equations.\par
}
\newpage 

\section{Introduction and Statement of the Main Results}
The \(Q\)-curvature is a natural higher order analogue of scalar curvature in conformal geometry and is closely connected with the GJMS operators. For the metric \(g\), its \(Q\)-curvature of order \(2m\) is given by
\[
Q_g^{(2m)}
=\frac{2}{n-2m}\phi^{-\frac{n+2m}{2}}
(-\Delta)^m\left(\phi^{\frac{n-2m}{2}}\right)
\]
in the non-critical case \(n>2m\), whereas in the critical case
\(n=2m\), it takes the form
\[
Q_g^{(2m)}=\phi^{-n}(-\Delta)^m(\ln\phi).
\]
Here, \(m,n\in\mathbb{N}\) satisfy \(m\geq 3\) and \(n\geq2m\), \(\Delta=\sum_{j=1}^n\partial_{x_j}^2\) denotes the Euclidean Laplacian, \(\phi\) is a smooth positive function on
\(\mathbb{R}^n\), and \(g=\phi^2|dx|^2\) is the corresponding conformally Euclidean metric. These curvatures were introduced by Branson and {\O}rsted \cite{Branson-Orsted1991} in the case \(n=2m=4\) and generalized to general dimensions by Branson \cite{Branson1995}. They are natural higher order analogues of scalar curvature.
Their construction is based on Fefferman and Graham's ambient metric \cite{Fefferman-Graham1985,Fefferman-Graham2012} and the GJMS operators introduced by Graham, Jenne, Mason and Sparling \cite{GJMS-1992}.
These operators form a family of conformally covariant differential operators whose leading terms are powers of the Laplacian. Further background on \(Q\)-curvature and conformally covariant operators can be found in \cite{Branson1995,GJMS-1992,Case-Gover2026} and the references therein.

Within this framework, a fundamental problem is the study of conformal metrics with constant \(Q\)-curvature. In the second order case, this problem is closely related to the Yamabe equation, for which important symmetry and classification results were established by Obata \cite{Obata-1971} and Caffarelli, Gidas and Spruck \cite{Caffarelli-Gidas-Spruck1989}. The study of higher order analogues has also attracted considerable attention. In particular, Lin \cite{Lin1998} classified positive solutions of a conformally invariant fourth order equation on \(\mathbb{R}^n\). This classification was subsequently extended to higher order conformally invariant equations by Wei and Xu \cite{Wei-Xu1999}. In the critical dimension \(n=2m\), Martinazzi \cite{Martinazzi2009} obtained classification results for the higher order Liouville equation on \(\mathbb{R}^{2m}\) under the assumption of finite total \(Q\)-curvature. Together, these works provide an important foundation for the classification theory of conformal metrics with constant \(Q\)-curvature. Beyond the classification of conformal metrics, another fundamental question concerns the relationship between \(Q\)-curvatures of different orders. More precisely, one may ask whether the positivity of \(Q_g^{(2m)}\) implies the positivity of \(Q_g^{(2k)}\) for \(1\leq k\leq m-1\). This question is also closely connected with the qualitative properties of solutions to higher order elliptic equations. To see this connection, consider first the non-critical case \(n>2m\). Setting \(u=\phi^{\frac{n-2m}{2}}\), the constant \(Q\)-curvature equation \(Q_g^{(2m)}\equiv q\) can be rewritten as the higher order Lane Emden equation
\[
(-\Delta)^m u=\frac{n-2m}{2}q\,u^{\frac{n+2m}{n-2m}}.
\]
In the critical case \(n=2m\), the corresponding equation takes the form of a higher order Liouville equation. More precisely, with \(w=\ln\phi\), it becomes
\[
(-\Delta)^m w=qe^{nw}.
\]
Unlike second order elliptic equations, higher order equations generally do not admit a maximum principle. Consequently, the positivity of a solution does not directly imply the positivity of its intermediate Laplacians. Therefore, understanding when such positivity properties hold is an important step toward investigating the signs of lower order \(Q\)-curvatures. Several studies have addressed related positivity questions through pointwise estimates and integral representations. For the fourth order H\'enon equation, Fazly, Wei and Xu \cite{Fazly-Wei-Xu2015} established a pointwise estimate for bounded positive solutions under suitable assumptions. In particular, this estimate implies the positivity of the scalar curvature of the associated conformal metric. Related results were subsequently obtained by Ng\^o and Ye \cite{Ngo-Ye2022} for the higher order Hardy-H\'enon equation
\[
(-\Delta)^m u=|x|^\sigma u^p.
\]
Under suitable assumptions, they established integral representations and super-polyharmonic properties of solutions. These results demonstrate the usefulness of integral representations in studying positivity properties for higher order equations, where the usual maximum principle is generally unavailable. Building on this approach, Li and Xu \cite{Li-Xu2025} systematically investigated the positivity of lower order \(Q\)-curvature in the non-critical case \(n>2m\). Under the assumption that \(Q_g^{(2m)}\) is positive and satisfies a polynomial lower bound at infinity, they established positivity results for the second and fourth order \(Q\)-curvatures. A key ingredient of their proof is an integral representation of the conformal factor. It should be noted that the slow decay condition provides the necessary estimates to establish this representation and justify differentiation
under the integral sign. The corresponding critical case \(n=2m\) was subsequently studied by Li, Wei and Xu \cite{Li-Wei-Xu2025}. Under suitable assumptions, they obtained analogous positivity results for \(Q_g^{(2)}\) and \(Q_g^{(4)}\). Taken together, these studies establish important positivity results for the second and fourth order \(Q\)-curvatures in both critical and non-critical dimensions.

The positivity of the sixth order \(Q\)-curvature, however, requires a more delicate analysis. For \(m\geq4\), V\'etois and Zeitler \cite{Vetois-Zeitler-2026} investigated this problem under a dimension-dependent condition, referred to as (A).

(A). The following conditions are assumed for the respective dimensional cases:
\begin{itemize}
\item[\((i)\)] If \(n>2m\), there exist \(s\in(-2m,0)\) and constants \(c,R>0\) such that
\[
Q_g^{(2m)}(x)\geq c|x|^s
\quad\text{for }x\in\mathbb R^n\setminus B(0,R).
\]
\item[\((ii)\)] If \(n=2m\), there exists \(R>0\) such that
\[
Q_g^{(2)}\geq0
\quad\text{and}\quad
Q_g^{(n)}\geq0
\quad\text{in }\mathbb R^n\setminus B(0,R).
\]
In addition, \(Q_g^{(n)}\not\equiv0\) in \(\mathbb R^n\).
\end{itemize}
Under this assumption, V\'etois and Zeitler proved that the non-negativity of \(Q_g^{(2m)}\) implies the strict positivity of \(Q_g^{(6)}\) whenever \(2m\leq n\leq4m-6\). Thus, sixth order positivity holds throughout this dimension-dependent range. However, the situation changes in sufficiently high dimensions. In particular, they constructed conformally Euclidean metrics for which \(Q_g^{(2m)}\) is strictly positive everywhere, while \(Q_g^{(6)}\) becomes negative at some point. Their construction applies when \(n>N_m\), where \(N_m\) denotes the largest real root of an explicit polynomial. Furthermore, they established the asymptotic relation \(N_m\sim\Lambda m\) as \(m\to\infty\), where \(\Lambda\simeq10.55\).

The aforementioned results establish positivity of the second order and fourth order \(Q\)-curvatures under suitable assumptions. However, they do not provide an explicit quantitative relationship between these two curvature quantities. The integral representations underlying their proofs offer a natural starting point for obtaining such estimates. Motivated by these observations, this paper aims to establish a new
pointwise lower bound for the fourth order \(Q\)-curvature in terms of the square of the second order \(Q\)-curvature. Our main result is stated as follows.
\begin{theorem}\label{them:main-1}
	Let \(m,n\in\mathbb N\) with \(m\geq 3\) and \(n\geq2m\). Suppose that \(g\) is a smooth conformally Euclidean metric on	\(\mathbb R^n\) satisfying assumption \((A)\) and \(Q_g^{(2m)}\geq0\) in \(\mathbb R^n\). Then,
	\[
	Q_g^{(4)}(x)\geq \widetilde{\Theta}_{m,n}\bigl(Q_g^{(2)}(x)\bigr)^2>0\quad \mbox{for every} \quad x\in\mathbb R^n,
	\]
	where
	\[
	\widetilde{\Theta}_{m,n}:=
	\begin{cases}
		\displaystyle
		\frac{(m-2)^3}{(m-1)^2},& n=2m;\\
		\displaystyle
		\frac{(m-2)\big[(m-2)n+4(m-1)\big]}{2(m-1)^2},& n>2m.
	\end{cases}
	\]
\end{theorem}

\begin{remark}
	Theorem \ref{them:main-1} establishes a quantitative lower bound for $Q_g^{(4)}$ in terms of the square of $Q_g^{(2)}$. The counterexamples of V\'etois and Zeitler \cite{Vetois-Zeitler-2026} rule out an analogous positive lower bound for $Q_g^{(6)}$ in sufficiently high dimensions. Therefore, we ask the following question in the range where positivity of $Q_g^{(6)}$ is known:
	
	\textbf{Question.} Let \(m,n\in\mathbb N\) with \(m\geq4\) and
	\(2m\leq n\leq4m-6\).
	Suppose that \(g\) is a smooth conformally Euclidean metric on
	\(\mathbb R^n\) satisfying assumption (A) and
	\(Q_g^{(2m)}\geq0\) in \(\mathbb R^n\).
	Does there exist a constant \(C_{m,n}>0\), depending only on
	\(m\) and \(n\), such that \(Q_g^{(6)}(x)\geq C_{m,n}\bigl(Q_g^{(2)}(x)\bigr)^3\) for every \(x\in\mathbb R^n\)?
\end{remark}

The quantitative curvature estimate in Theorem \(\ref{them:main-1}\) also has consequences for higher order elliptic equations. In particular, it leads to explicit lower bounds for biharmonic expressions involving powers or exponentials of the solutions in terms of squared Laplacian expressions. These inequalities can be formulated in both the non-critical and critical cases, as shown below.

\begin{theorem}\label{them:main-2}
	 Let \(\widetilde{\Theta}_{m,n}\) be the constant defined in Theorem \(\ref{them:main-1}\). Then the following statements hold:
	
	\((i)\) Critical case \(n=2m\). Suppose that \(u\in C^\infty(\mathbb R^n)\) satisfies
\begin{equation}\label{eqn:critical-case-assume}
	(-\Delta)^m u=f(x)e^{nu}\quad\text{in }\mathbb R^n,
\end{equation}
	where \(f \geq 0\) and \(f \not\equiv 0\) in \(\mathbb R^n\). Assume further that there exists \(R>0\) such that 
	\[
	\Delta u+\frac{n-2}{2}|\nabla u|^2\leq 0 
	\]
	 for \( |x|>R \). 
	 Then,
	\[
	\begin{aligned}
		\Delta^2e^{\frac{n-4}{2}u}\geq
		\frac{2(n-4)\widetilde{\Theta}_{m,n}}{(n-2)^2}e^{-\frac n2u}
		\left((-\Delta)e^{\frac{n-2}{2}u}\right)^2>0.
	\end{aligned}
	\]
	
	\((ii)\) Non-critical case \(n>2m\). Suppose that \(u\in C^\infty(\mathbb R^n)\) is a positive solution of
	\begin{equation}\label{eqn:non-critical-case-assume}
(-\Delta)^m u=f(x)u^{\frac{n+2m}{n-2m}}\quad\text{in }\mathbb R^n,
	\end{equation}
	where \(f \geq 0\) in \(\mathbb R^n\). Assume further that there exist \(s\in(-2m,0)\) and \(c,R>0\) such that \(f(x) \geq c|x|^s\) for \(|x|>R\). Then,
	\[
	\begin{aligned}
		\Delta^2\left(u^{\frac{n-4}{n-2m}}\right)\geq
		\frac{2(n-4)\widetilde{\Theta}_{m,n}}{(n-2)^2}u^{-\frac{n}{n-2m}}
		\left((-\Delta)\left(u^{\frac{n-2}{n-2m}}\right)\right)^2>0.
	\end{aligned}
	\]
\end{theorem}


\section{Quantitative Lower Bounds for Fourth-Order Q-Curvature}
Throughout this section, we work under the assumptions of Theorem \ref{them:main-1}. Write $g=\phi^2|dx|^2$ and set
\[
u=\begin{cases}
 \phi^{\frac{n-2m}{2}},&n>2m;\\
 \ln\phi,&n=2m.
\end{cases}
\]
The integral representation results of \cite[Theorem 2.6]{Li-Xu2025} and \cite[Theorem 3.8 and Lemma 3.7]{Li-Wei-Xu2025} yield
\begin{equation}\label{eqn:section-4-u-express}
	u(x)=
	\begin{cases}
		\displaystyle\int_{\mathbb R^n}|x-y|^{2m-n}\,d\mu_g^{(2m)}(y),&\quad \mbox{if}\quad n>2m;\\[2mm]
		\displaystyle\int_{\mathbb R^n}\ln \Big(\frac{|y|}{|x-y|}\Big)d\mu_g^{(2m)}(y)+C,&\quad \mbox{if}\quad n=2m,
	\end{cases}
\end{equation}
where \(C\) is a positive constant.
In the non-critical case, the proof of \cite[Theorem 2.6]{Li-Xu2025} also applies when $Q_g^{(2m)}$ is nonnegative everywhere and satisfies the positive lower bound in (A) near infinity. Its estimates use the positive lower bound only near infinity and nonnegativity elsewhere. Here \(d\mu_g^{(2m)}\) is the measure defined by
\[
d\mu_g^{(2m)}(y):=
\begin{cases}
	\displaystyle
	\frac{\Gamma\left(\frac n2-m+1\right)}
	{2^{2m-1}(m-1)!\Gamma\left(\frac n2\right)\omega_{n-1}}
	Q_g^{(2m)}(y)u(y)^{\frac{n+2m}{n-2m}}\,dy,
	& n>2m;\\[3mm]
	\displaystyle
	\frac{1}
	{2^{n-2}\left(\left(\frac n2-1\right)!\right)^2\omega_{n-1}}
	Q_g^{(n)}(y)e^{nu(y)}\,dy,
	& n=2m,
\end{cases}
\]
and \(\omega_{n-1}:=|\mathbb S^{n-1}|=\frac{2\pi^\frac{n}{2}}{\Gamma(\frac{n}{2})}\) denotes the surface area of the unit sphere in \(\mathbb{R}^n\). 
For \(l\geq1\), the corresponding product measure on \((\mathbb R^n)^l\) is denoted by \((\mu_g^{(2m)})^{\otimes l}\), with
\[
d(\mu_g^{(2m)})^{\otimes l}(y_1,\ldots,y_l)
=
\prod_{j=1}^{l}d\mu_g^{(2m)}(y_j).
\]
In the critical case \(n=2m\), assumption (A), the global nonnegativity of \(Q_g^{(n)}\) and \cite[Theorem 3.8]{Li-Wei-Xu2025} imply \(0<\lambda:=\mu_g^{(n)}(\mathbb R^n)\le2\).
For fixed \(x\in\mathbb R^n\), we give the following notation:
\[
V(y):=\frac{x-y}{|x-y|^2},\qquad Z_i:=\frac{1}{|x-y_i|^2},
\]
\[
 X(y):=V(y)-\overline V(x),
\]
\[
Z_{i,j}:=\left|\frac{x-y_i}{|x-y_i|^2}-\frac{x-y_j}{|x-y_j|^2}\right|^2,
\]
and
\[
\overline V(x):=\frac{\displaystyle\int_{\mathbb R^n}V(y)|x-y|^{2m-n}\,d\mu_g^{(2m)}(y)}{\displaystyle\int_{\mathbb R^n}|x-y|^{2m-n}\,d\mu_g^{(2m)}(y)}.
\]
For \(y\ne x\), direct differentiation gives
\[
\nabla\ln|x-y|=\frac{x-y}{|x-y|^2},
\]
\[
\Delta\ln|x-y|=\frac{n-2}{|x-y|^2},
\]
\[
\nabla|x-y|^{2m-n}=-(n-2m)|x-y|^{2m-n}V(y),
\]
and
\[
\Delta|x-y|^{2m-n}=-2(n-2m)(m-1)|x-y|^{2m-n}|V(y)|^2.
\]
Moreover, as established in \cite{Li-Wei-Xu2025} and \cite{Li-Xu2025}, the integral representations of \(u\) can be differentiated under the integral sign to the required orders in both the non-critical case \(n>2m\) and the critical case \(n=2m\). To be more precise, for the non-critical case \(n>2m\), the integral representation of \(u\) gives
\begin{equation}\label{eqn:nabla-u-x}
	\begin{aligned}
		\nabla u(x)&=-(n-2m)\int_{\mathbb R^n}V(y)|x-y|^{2m-n}\,d\mu_g^{(2m)}(y)\\
		&=-(n-2m)u(x)\overline V(x),
	\end{aligned}
\end{equation}
and
\begin{equation}\label{eqn:Delta-u-x}
	\Delta u(x)=-2(n-2m)(m-1)\int_{\mathbb R^n}|V(y)|^2|x-y|^{2m-n}\,d\mu_g^{(2m)}(y).
\end{equation}
In the critical case \(n=2m\), the logarithmic integral representation yields
\[
\begin{aligned}
	\nabla u(x)
	=-\int_{\mathbb R^n}\frac{x-y}{|x-y|^2}\,d\mu_g^{(n)}(y)
\end{aligned}
\]
and
\[
\begin{aligned}
	\Delta u(x)
	=-(n-2)\int_{\mathbb R^n}\frac{1}{|x-y|^2}\,d\mu_g^{(n)}(y).
\end{aligned}
\]

\textbf{Proof of Theorem \ref{them:main-1}}. We first consider the critical case \(n=2m\). Let \(g=e^{2u}|dx|^2\) and define
\[
b(x):=\frac12\int_{\mathbb R^{2n}}Z_{1,2}\,d\mu_g^{(n)}(y_1)d\mu_g^{(n)}(y_2).
\]
Using \cite[(4.3)]{Li-Wei-Xu2025} and the conformal transformation formula for \(Q_g^{(2)}\) under the normalization adopted here, we have
\[
\begin{aligned}
e^{2u}Q_g^{(2)}&=\frac{2-\lambda}{2}(-\Delta u)+\frac{n-2}{2}b\\
&=\frac{(2-\lambda)(n-2)}{2}\int_{\mathbb R^n}\frac{1}{|x-y|^2}\,d\mu_g^{(n)}(y)+\frac{n-2}{2}b.
\end{aligned}
\]
To establish a quantitative lower bound for \(Q_g^{(4)}\), we return to the calculation leading to \cite[(4.6)-(4.8)]{Li-Wei-Xu2025}. Retaining the nonnegative \(b^2\)-term discarded in that estimate yields
\[
\begin{aligned}
	\frac4{(n-4)^2}e^{-\frac{n-4}{2}u}\Delta^2e^{\frac{n-4}{2}u}
	&\geq\frac{(n-4)^2(2-\lambda)}{4(n-2)}\left(\frac{2}{n-4}-\frac{\lambda}{n-2}\right)(\Delta u)^2\\
	&\quad +\frac{(n-4)^2(2-\lambda)}{2(n-2)}(-\Delta u)b+\frac{(n-4)^2}{4}b^2\\
	&=\frac{(n-4)^2(2-\lambda)}{4(n-2)}\left(\frac{2-\lambda}{n-2}+\frac{4}{(n-4)(n-2)}\right)(\Delta u)^2\\
	&\quad +\frac{(n-4)^2(2-\lambda)}{2(n-2)}(-\Delta u)b+\frac{(n-4)^2}{4}b^2\\
	&=\frac{(n-4)^2}{(n-2)^2}\left[\frac{2-\lambda}{2}(-\Delta u)+\frac{n-2}{2}b\right]^2\\
	&\quad+\frac{(n-4)(2-\lambda)}{(n-2)^2}(\Delta u)^2\\
	&\geq\frac{(n-4)^2}{(n-2)^2}\left[\frac{2-\lambda}{2}(-\Delta u)+\frac{n-2}{2}b\right]^2\\
	&=\frac{(n-4)^2}{(n-2)^2}e^{4u}\left(Q_g^{(2)}\right)^2.
\end{aligned}
\]
Applying the conformal transformation formula \cite[(1.4)]{Li-Wei-Xu2025} with \(k=2\) and the normalization adopted here gives
\begin{equation}\label{eqn:Q4-Q2-rel-n=2m}
	\begin{aligned}
		Q_g^{(4)}&=\frac2{n-4}e^{-\frac{n+4}{2}u}\Delta^2e^{\frac{n-4}{2}u}
		\geq\frac{(n-4)^3}{2(n-2)^2}\left(Q_g^{(2)}\right)^2
		=\frac{(m-2)^3}{(m-1)^2}\left(Q_g^{(2)}\right)^2.
	\end{aligned}
\end{equation}

We now turn to the non-critical case \(n>2m\) and consider the conformally Euclidean metric \(g=u^{\frac4{n-2m}}|dx|^2\).
For this purpose, we use the quantities \(A(u)\), \(A_2(x)\), and \(A_3(x)\) introduced in Section 3 of \cite{Li-Xu2025}, together with \(B(u)\) defined in their Section 4. Fix \(x\in\mathbb R^n\) and define
\[
F(y_1):=\int_{\mathbb R^n}Z_{1,2}|x-y_2|^{2m-n}\,d\mu_g^{(2m)}(y_2).
\]
By \cite[Lemma 3.3 and (3.7)]{Li-Xu2025} and Fubini's theorem, the integral representations can be rewritten as
\[
A(u)=
\int_{\mathbb R^n}
F(y_1)|x-y_1|^{2m-n}\,
d\mu_g^{(2m)}(y_1)
\]
and
\[
\begin{aligned}
	A_2(x)&=2\int_{\mathbb R^{3n}}Z_{1,2}Z_{1,3}\prod_{i=1}^{3}|x-y_i|^{2m-n}\,d\mu_g^{(2m)}(y_1)\,d\mu_g^{(2m)}(y_2)\,d\mu_g^{(2m)}(y_3)\\
	&=2\int_{\mathbb R^n}
	\Big(\int_{\mathbb R^n}Z_{1,2}|x-y_2|^{2m-n}\,d\mu_g^{(2m)}(y_2)\Big)\\
	&\quad\times
	\Big(\int_{\mathbb R^n}Z_{1,3}|x-y_3|^{2m-n}\,d\mu_g^{(2m)}(y_3)\Big)
	\times|x-y_1|^{2m-n}\,d\mu_g^{(2m)}(y_1)\\
	&=2\int_{\mathbb R^n}
	F(y_1)^2|x-y_1|^{2m-n}\,
	d\mu_g^{(2m)}(y_1).
\end{aligned}
\]
Applying the Cauchy-Schwarz inequality and recalling 
\[
u(x)=\int_{\mathbb R^n}|x-y_1|^{2m-n}\,d\mu_g^{(2m)}(y_1),
\] 
we obtain that
\[
\begin{aligned}
	A(u)^2&=\left(\int_{\mathbb R^n}(F(y_1)|x-y_1|^\frac{2m-n}{2})\times |x-y_1|^\frac{2m-n}{2}\,d\mu_g^{(2m)}(y_1)\right)^2\\
	&\leq\left(\int_{\mathbb R^n}F(y_1)^2|x-y_1|^{2m-n}\,d\mu_g^{(2m)}(y_1)\right)\\
	&\quad\times\left(\int_{\mathbb R^n}|x-y_1|^{2m-n}\,d\mu_g^{(2m)}(y_1)\right)\\
	&=\frac{A_2}{2}u(x),
\end{aligned}
\]
which means that
\[
uA_2(x)\geq2A(u)^2.
\]
Furthermore, \cite[Lemma 3.5]{Li-Xu2025} implies that 
\[
u^2A_3(x)+A(u)^2-uA_2(x)\geq0,
\]
where \(A_3(x)\) is given in \cite[(3.3)]{Li-Xu2025}.
Combining this inequality with \(uA_2(x)\geq2A(u)^2\) and \cite[(4.7)]{Li-Xu2025}, we derive that
\begin{equation}\label{eqn:Bu-ngeq2m-Au}
	\begin{aligned}
		B(u)&:=\frac{\Delta(u^{\frac{n-4}{n-2m}-1}\Delta u)}{(m-2)(n-2m)(m-1)}-\Delta(u^{\frac{n-4}{n-2m}-2}A(u))\\
		&=u^{\frac{n-4}{n-2m}-4}\Big[(2m-2-(n-2m+2))(m-(n-2m+2))A(u)^2\\
		&\quad +(n-2m+2)(2m-2-(n-2m+2))uA_2+(n-2m+2)^2u^2A_3\Big]\\
		&=u^{\frac{n-4}{n-2m}-4}\Big[\big(2m(m-1)+(m-2)(n-2m+2)\big)A(u)^2\\
		&\quad+2(m-1)(n-2m+2)\big(uA_2-2A(u)^2\big)\\
		&\quad+(n-2m+2)^2\big(u^2A_3+A(u)^2-uA_2\big)\Big]\\
		&\geq\big(2m(m-1)+(m-2)(n-2m+2)\big)u^{\frac{n-4}{n-2m}-4}A(u)^2\\
		&=\big[(m-2)n+4(m-1)\big]u^{\frac{n-4}{n-2m}-4}A(u)^2.
	\end{aligned}
\end{equation}
Using \cite[(1.2), (4.2) and (4.4)]{Li-Xu2025} and adjusting to the normalization adopted here, we deduce that
\begin{equation}\label{eqn:Q2-ngeq2m-Au}
	\begin{aligned}
		Q_g^{(2)}&=\frac{2}{n-2}\left[(n-2)(m-1)u^{-2-\frac{4}{n-2m}}A(u)\right]\\
		&=2(m-1)u^{-2-\frac{4}{n-2m}}A(u)
	\end{aligned}
\end{equation}
and
\begin{equation}\label{eqn:Q4-ngeq2m-Bu}
	\begin{aligned}
		Q_g^{(4)}&=\frac{2}{n-4}\left[(m-2)(n-4)u^{-\frac{n+4}{n-2m}}B(u)\right]\\
		&=2(m-2)u^{-\frac{n+4}{n-2m}}B(u).
	\end{aligned}
\end{equation}
Combining (\ref{eqn:Bu-ngeq2m-Au})-(\ref{eqn:Q4-ngeq2m-Bu}), we arrive at
\begin{equation}\label{eqn:Q4-Q2-rel-ngeq2m}
	\begin{aligned}
		Q_g^{(4)}(x)&\geq2(m-2)\big[(m-2)n+4(m-1)\big]u^{-4-\frac{8}{n-2m}}A(u)^2\\
		&=\frac{(m-2)\big[(m-2)n+4(m-1)\big]}{2(m-1)^2}\bigl(Q_g^{(2)}(x)\bigr)^2.
	\end{aligned}
\end{equation}
The estimates (\ref{eqn:Q4-Q2-rel-n=2m}) and (\ref{eqn:Q4-Q2-rel-ngeq2m}) establish that 
\[
Q_g^{(4)}(x)\geq\widetilde{\Theta}_{m,n}\bigl(Q_g^{(2)}(x)\bigr)^2
\]
 and
\[
\widetilde{\Theta}_{m,n}:=
\begin{cases}
	\displaystyle
	\frac{(m-2)^3}{(m-1)^2},& n=2m;\\
	\displaystyle
	\frac{(m-2)\big[(m-2)n+4(m-1)\big]}{2(m-1)^2},& n>2m.
\end{cases}
\]
Since $Q_g^{(2m)}$ is smooth, nonnegative and not identically zero, the corresponding measure has a positive density on a nonempty open set. Therefore, the identity $Z_{1,2}=\frac{|y_1-y_2|^2}{|x-y_1|^2|x-y_2|^2}$ gives $b(x)>0$ in the critical case and $A(u)>0$ in the non-critical case. Together with $0<\lambda\leq2$, the preceding formulas imply $Q_g^{(2)}(x)>0$ in both cases. Since \(\widetilde{\Theta}_{m,n}>0\), we deduce that 
\[
Q_g^{(4)}(x)\geq\widetilde{\Theta}_{m,n}\bigl(Q_g^{(2)}(x)\bigr)^2>0
\]
for every \(x\in\mathbb R^n\). This completes the proof.

\hfill\qedsymbol\

\section{Applications of Q-Curvature Positivity to Higher Order Elliptic Equations}
Let \(u\in C^\infty(\mathbb R^n)\) and consider the conformally Euclidean metric
\[
g=
\begin{cases}
	\displaystyle
	u^{\frac{4}{n-2m}}|dx|^2,& n>2m;\\
	\displaystyle
	e^{2u}|dx|^2,& n=2m,
\end{cases}
\]
where \(u>0\) is assumed in the non-critical case \(n>2m\).
Under the normalization adopted here, the conformal transformation formula for the higher order \(Q\)-curvature takes the form
\[
Q_g^{(2m)}
=
\begin{cases}
	\displaystyle
	\frac{2}{n-2m}u^{-\frac{n+2m}{n-2m}}(-\Delta)^m u,& n>2m;\\
	\displaystyle
	e^{-nu}(-\Delta)^m u,& n=2m.
\end{cases}
\]
For the lower order \(Q\)-curvatures, the corresponding formulas are
\[
Q_g^{(2k)}
=
\begin{cases}
	\displaystyle
	\frac{2}{n-2k}u^{-\frac{n+2k}{n-2m}}(-\Delta)^k\left(u^{\frac{n-2k}{n-2m}}\right),
	& n>2m;\\
	\displaystyle
	\frac{2}{n-2k}
	e^{-\frac{n+2k}{2}u}
	(-\Delta)^k\left(e^{\frac{n-2k}{2}u}\right),& n=2m,
\end{cases}
\]
where \(1\leq k\leq\min\{2,m-1\}\).
In particular, the cases \(k=1,2\) correspond to the second order and fourth order \(Q\)-curvatures, respectively. These identities allow us to translate the curvature inequalities established earlier into quantitative differential inequalities for higher-order elliptic equations.

\textbf{Proof of Theorem \ref{them:main-2}}. In the critical case \(n=2m\), the higher order \(Q\)-curvature satisfies 
\[
Q_g^{(n)}=e^{-nu}(-\Delta)^m u=f(x).
\]
Hence, \(Q_g^{(n)}\geq0\) in \(\mathbb R^n\) and \(Q_g^{(n)}\not\equiv0\). Moreover, the second order conformal transformation formula gives 
\[
Q_g^{(2)}=-e^{-2u}\left(\Delta u+\frac{n-2}{2}|\nabla u|^2\right).
\]
The assumed differential inequality \(\Delta u+\frac{n-2}{2}|\nabla u|^2\leq0\) for \(|x|>R\)
therefore implies that \(Q_g^{(2)}\geq0\) outside a compact set. Thus, assumption (A) is satisfied. It follows from Theorem \(\ref{them:main-1}\) that 
\[
Q_g^{(4)}\geq\widetilde{\Theta}_{m,n}(Q_g^{(2)})^2>0.
\]
To derive the corresponding differential inequality, we use the facts that 
\[
Q_g^{(2)}=\frac2{n-2}e^{-\frac{n+2}{2}u}(-\Delta)e^{\frac{n-2}{2}u}
\]
 and 
 \[
 Q_g^{(4)}=\frac2{n-4}e^{-\frac{n+4}{2}u}\Delta^2e^{\frac{n-4}{2}u}.
 \]
Therefore,
\[
\begin{aligned}
	\Delta^2e^{\frac{n-4}{2}u}&=\frac{n-4}{2}e^{\frac{n+4}{2}u}Q_g^{(4)}\\
	&\geq\frac{n-4}{2}\widetilde{\Theta}_{m,n}e^{\frac{n+4}{2}u}(Q_g^{(2)})^2\\
	&=\frac{2(n-4)\widetilde{\Theta}_{m,n}}{(n-2)^2}e^{-\frac n2u}
	\left[(-\Delta)e^{\frac{n-2}{2}u}\right]^2>0.
\end{aligned}
\]

In the non-critical case \(n>2m\), combining the conformal transformation formula with (\ref{eqn:non-critical-case-assume}) yields
\[
Q_g^{(2m)}=\frac{2}{n-2m}u^{-\frac{n+2m}{n-2m}}(-\Delta)^m u=\frac{2}{n-2m}f(x).
\]
Thus, the assumptions on \(f\) ensure that \(Q_g^{(2m)}\geq0\) in \(\mathbb R^n\) and that \(g\) satisfies assumption (A). Consequently, Theorem \(\ref{them:main-1}\) gives 
\[
Q_g^{(4)}\geq \widetilde{\Theta}_{m,n}(Q_g^{(2)})^2>0.
\]
To express these estimates in terms of \(u\), we recall the conformal transformation formulas under our normalization:
\[
Q_g^{(2)}=\frac{2}{n-2}u^{-\frac{n+2}{n-2m}}(-\Delta)\left(u^{\frac{n-2}{n-2m}}\right),
\]
and
\[ Q_g^{(4)}=\frac{2}{n-4}u^{-\frac{n+4}{n-2m}}\Delta^2\left(u^{\frac{n-4}{n-2m}}\right).
\]
Substituting these expressions into the fourth order curvature inequality yields
\[
\begin{aligned}
	\Delta^2\left(u^{\frac{n-4}{n-2m}}\right)&=\frac{n-4}{2}u^{\frac{n+4}{n-2m}}Q_g^{(4)}\\
	&\geq\frac{n-4}{2}\widetilde{\Theta}_{m,n}u^{\frac{n+4}{n-2m}}(Q_g^{(2)})^2\\
	&=\frac{2(n-4)\widetilde{\Theta}_{m,n}}{(n-2)^2}u^{-\frac{n}{n-2m}}
	\left[(-\Delta)\left(u^{\frac{n-2}{n-2m}}\right)\right]^2\\
	&>0.
\end{aligned}
\]
This completes the proof.

\hfill\qedsymbol\

\vspace{0.5cm}

\noindent\textbf{Funding.} This work is supported by the National Natural Science Foundation of China (Nos. 11671181 and 12371402) and the Natural Science Foundation of Gansu Province (Nos. 21JR7RA535 and 24JRRA414).
\\[-0.3cm]

\noindent \textbf{Conflict of interest.}
On behalf of all authors, the corresponding author states that there is no conflict of interest.
\\[-0.3cm]

\noindent \textbf{Authors' contributions.}
All authors have contributed equally.
\\[-0.3cm]

\noindent \textbf{Data Availability.}
This study is theoretical. No datasets were generated or analysed during the current study.

\end{document}